\documentclass[11pt,twoside]{article}
\usepackage{latexsym,amsmath,amssymb,times}

\newif\ifdviwin

\usepackage{titlesec}
	
\titleformat{\section}{\large\bfseries\center}{\thesection}{1em}{\vspace{-.3cm}}
\titleformat{\subsection}[runin]{\bfseries}{\thesubsection}{1em}{}

\usepackage[english]{babel}
\usepackage{indentfirst}
\usepackage[mathscr]{eucal}
\usepackage{amssymb,amsmath,amsfonts}
\usepackage{fancybox,fancyhdr}
\usepackage{graphicx}
\usepackage[utf8]{inputenc}
\usepackage{mathrsfs}
\usepackage{float}
\usepackage{color}
\usepackage{upgreek}
\usepackage[pdftex]{hyperref}
\hypersetup{colorlinks=true,linkcolor=blue,citecolor=blue,urlcolor=blue}
\newcommand{\arxivref}[1]{\href{https://arxiv.org/abs/#1}{arXiv:#1}}
\newcommand{\doiref}[1]{\href{https://doi.org/#1}{{\small doi\kern.05em:\allowbreak\detokenize{#1}}}}
\usepackage{enumitem}
\setlist[enumerate]{
  topsep=6pt,      % espacio antes y después de la lista
  partopsep=0pt,   % espacio extra si la lista empieza un párrafo
  itemsep=0pt,     % espacio entre ítems
  parsep=4pt,      % espacio entre párrafos *dentro* de un mismo ítem
  leftmargin=*,    % opcional: ajusta el margen
}

\newif\ifdviwin

\dviwintrue

\def\r{\mathbb R}
\def\h{\mathbb H}
\def\s{\mathbb{S}}

\def\e{\mathbb E}
\def\ekt{\mathbb{E}(\kappa,\tau)}
\def\rkt{\mathcal{R}(\kappa,\tau)}

\def\pd{\partial D}
\def\t{\textbf{t}}

\def\n{\textbf{n}}
\def\div{\mathrm{div}}

\def\mk{\mathbb{M}^2(\kappa)}
\def\sb{S^3_b(\kappa,\tau)}
\def\bx{\bar{X}}
\def\bk{\bar{\kappa}}
\def\bt{\bar{\tau}}
\def\bh{\bar{H }}
\def\bg{\bar{\gamma}}
\def\l{\ell}

 \newtheorem{defi}{Definition}[section]
 \newtheorem{teo}{Theorem}

 \newtheorem{lem}[defi]{Lemma}
 
 \newtheorem{remark}[defi]{Remark}

 \newenvironment{proof}{\rm \trivlist \item[\hskip \labelsep{\it
      Proof}.]}{\nopagebreak \hfill $\Box$ \endtrivlist}

\numberwithin{equation}{section}

\begin{document}
\thispagestyle{empty}
%\mbox{}\vspace{0.4cm}

\begin{center}
%\rule{16cm}{1.5pt}\vspace{0.5cm}

\renewcommand{\thefootnote}{\,}
{\Large \bf The spherical cap conjecture in homogeneous three-manifolds
\footnote{\hspace{-.75cm}
\emph{Mathematics Subject Classification: 53A10, 53C42, 53C30, 58J50} 

\noindent\emph{Keywords}: Constant mean curvature disk; homogeneous 3-manifolds; circular boundary; sister immersions.}}\\
\vspace{0.5cm} {Antonio Bueno}\\
%\rule{16cm}{1.5pt}
\end{center}
\vspace{.5cm}

%\begin{abstract}
%Let $M$ be a simply connected homogeneous three-manifold with isometry group of dimension 4. We prove that any immersion of a compact disk with constant mean curvature in $M$ whose boundary is mapped diffeomorphically onto a circle is a spherical cap of the canonical example intersecting orthogonally the rotation axis.
%\end{abstract}

\begin{abstract}
We prove that any immersion of a compact disk with constant mean curvature in a homogeneous, simply connected three-manifold with isometry group of dimension 4 and whose boundary is mapped diffeomorphically onto a circle is a spherical cap of the canonical rotational surface intersecting orthogonally the rotation axis.
\end{abstract}

\section{Introduction}

A classical question in the theory of constant mean curvature (cmc) surfaces in $\r^3$ is determine whether an immersed cmc disk with boundary a circle is a planar disk or a spherical cap. This problem was known as the spherical cap conjecture and has been recently solved independently by J. M. Espinar \cite{esp} and by D. Maximo and I. Nunes \cite{manu}, following different approaches. The ideas developed in the latter were adapted by R. López \cite{lop2} to settle the problem in the sphere and in hyperbolic space. 

In this paper, we solve the spherical cap conjecture in any homogeneous, simply connected three-manifold $M$ with isometry group of dimension 4.

\begin{teo}\label{t1}
Let $X:D\to M$ be an immersion of a compact disk with constant mean curvature $H$ such that $X_{|_{\pd}}$ is a diffeomorphism onto a circle. Then, $X$ parametrizes a spherical cap of the canonical rotational surface in $M$ intersecting orthogonally the rotation axis.

Moreover, if $4H^2+\kappa\leq0$, the same conclusion holds if $D$ is any compact surface with boundary, which is then necessarily diffeomorphic to a closed disk.
\end{teo}
Let us revisit some results that have influenced and motivated this line of inquiry.

A celebrated result of H. Hopf \cite{hop} states that any immersed cmc sphere in $\r^3$ is a round sphere. For his proof, Hopf defined a quadratic differential on every surface in $\r^3$ that vanishes on umbilical points and that is holomorphic when the mean curvature is constant. Since any such differential vanishes on the Riemann sphere, the result follows. This is a consequence of the Codazzi equation and his proof generalizes immediately in space forms. Alternatively, one can also use the Poincaré-Hopf index theorem applied to principal line fields. Here, the topological restriction is essential, as Wente \cite{wen} constructed an immersed cmc torus that contradicted the conjecture that any closed cmc surface should be a round sphere.

Until its resolution, partial results approaching the spherical cap conjecture were made throughout the years: see e.g. \cite{alp,bse,lop,lomo}. The spherical cap conjecture can be thought as the boundary analog of the Hopf problem; in general, many classical results for closed cmc surfaces in $\r^3$ have counterparts for surfaces with compact boundary that remain open. We refer the reader to the survey of open problems of R. López \cite{lop1} regarding this subject and in general \cite{loplibro} for an extensive monograph of cmc surfaces with compact boundary. Perhaps, the most outstanding open problem in the theory is when $X$ is an embedding and $D$ has arbitrary topology, which corresponds to the boundary version of Alexandrov's uniqueness result \cite{ale}.

The hypotheses in the spherical cap conjecture cannot be relaxed. The circular boundary is necessary since there are compact pieces of unduloids that are cmc disks and whose boundaries are not circular. As for the disk, for every $g\geq3$, N. Kapouleas \cite{kap} constructed compact immersed cmc surfaces of genus $g$ and with circular boundary. These examples lie in a half-space and are not embedded.

The Hopf problem can also be posed in further ambient manifolds other than space forms. The next most symmetric are the homogeneous three-manifolds with isometry group of dimension 4. These spaces admit Riemannian submersions of bundle curvature $\tau$ onto the complete, simply connected surface of constant curvature $\kappa$, and are widely known as the $\ekt$ spaces. It is known that if $4H^2+\kappa>0$, there exists a rotational sphere $S_H$ of constant mean curvature $H$. For the existence and description of these spheres, see \cite[Theorem 4.1]{femiICM} and \cite{tor}. When $4H^2+\kappa\leq0$, which necessarily holds only if $\kappa\leq0$, the canonical example intersecting the rotation axis is an entire, rotational graph $E_H$; see e.g. \cite{nsst,pen}. 

A fundamental result that initiated an active and fruitful theory in these spaces is the resolution of the Hopf problem due to U. Abresch and H. Rosenberg \cite{abro1,abro2}, who proved that $S_H$ is unique among cmc immersions of a sphere; see also \cite[Theorem 4.5]{femiICM}. For their proof, they defined the \emph{Abresch-Rosenberg differential}, a quadratic differential that is holomorphic on every cmc surface in $\ekt$. It therefore vanishes on every immersed cmc sphere and as a by-product they proved the uniqueness of $S_H$. We refer the reader to \cite{dan,dhm,femiICM} for an outline of the development of this theory.

An analogous spherical cap problem can be posed in the $\ekt$ spaces, but some notions must be stated. First, by circle we mean a nontrivial orbit of the group of rotations about a fiber of the Riemannian submersion; in particular, we allow a Hopf fiber of a Berger sphere to be the boundary of the immersion. Second, if we let $\Sigma_H$ denote either $S_H$ or $E_H$, by spherical cap of $\Sigma_H$ bounded by $\Gamma_R$ we mean the restriction of its immersion to a compact disk in its parameter domain bounded by a parallel that is mapped diffeomorphically onto $\Gamma_R$. It has a single component in $E_H$ and two in $S_H$, all of them intersecting orthogonally the rotation axis. Under the weak stability assumption, the problem was solved by Y. Zhang for $\tau=0$ \cite{zha}, and by the author \cite{bue} for $\tau>0$ under the additional assumptions $H>0$, $4H^2+\kappa>0$ and $\kappa\leq 4\tau^2$. 

Let us outline the proof of Theorem \ref{t1}. Our approach is inspired by the work of Espinar \cite{esp}, who combined the Lawson correspondence with a length estimate for a curve joining two antipodal points in $\s^3$. The Lawson correspondence is a consequence of the Gauss and Codazzi equations in space forms. In our setting, the Lawson correspondence was generalized by B. Daniel \cite{dan} to the context of homogeneous spaces, in terms of their fundamental data: the geometric quantities that give necessary and sufficient conditions for the existence of an isometric immersion in an $\ekt$ space, see \cite[Sections 2.3, 2.4]{dhm}. This correspondence has been used, for example, in the context of extending the conjugate
Plateau construction in $\ekt$ spaces and to construct new examples of cmc surfaces in $\mk\times\r$ \cite{mato}. After ruling out some particular cases, we can choose a specific \emph{sister immersion} so that it always takes values in a Berger sphere. We recover in Section \ref{sec24} a flux formula used by the author in his previous work \cite{bue} and establish an integral estimate for the vertical component of the unit tangent vector to the \emph{sister boundary} in Section \ref{sec32}. Combining the flux identities and the estimate for the original immersion, we prove that $X$ meets the section $\{z=0\}$ at a constant angle along $\Gamma_R$. In Section \ref{sec4}, we prove Theorem \ref{t1}, first when $4H^2+\kappa>0$ in Section \ref{sec41} with a gluing argument, and then when $4H^2+\kappa\leq0$ in Section \ref{sec42} invoking the maximum principle.

\section{Preliminaries and first results}\label{secprelim}

\subsection{The \texorpdfstring{$\ekt$}{E(kappa,tau)} spaces.}\label{sec21} Given $\kappa,\tau\in\r$ with $\kappa\ne4\tau^2$, let $\ekt$ denote the simply connected homogeneous three-manifold with four-dimensional isometry group and parameters $\kappa,\tau$ (see \cite{dan,dhm}). This space admits a Riemannian submersion onto the complete, simply connected surface $\mk$ of constant curvature $\kappa$ and with bundle curvature $\tau$. If $\pi_\kappa:\ekt\to\mathbb{M}^2(\kappa)$ is the Riemannian submersion, the \emph{fibers} $\pi_\kappa^{-1}(q),\ q\in\mathbb{M}^2(\kappa)$ are the integral lines of a unit Killing vector field $\xi$ whose flow is known as the \emph{vertical translations}. Furthermore, the fibers are geodesics and in a Berger sphere ($\kappa>0$, $\tau\ne0$) they are closed curves. For any $Y\in\mathfrak{X}(\ekt)$ we have
$$
\nabla_Y\xi=\tau Y\times\xi,
$$ 
where $\nabla$ is the Levi-Civita connection of $\ekt$. In the sequel, after reversing the orientation if needed, we assume $\tau\geq0$.

We use the coordinate model of \cite[Section~2.1]{gami}. It is global when $\kappa\leq0$. When $\kappa>0$ it is the universal cover of $\ekt\setminus\pi_\kappa^{-1}(q)$ for some $q\in\mk$. We define $\rkt$ as $\r^3$ if $\kappa\geq0$ or $D(2/\sqrt{-\kappa})\times\r$ if $\kappa<0$, endowed with the metric
\begin{equation}\label{eqmetricaEkt}
\langle,\rangle=\lambda^2(dx^2+dy^2)+(dz+\lambda\tau(ydx-xdy))^2,\qquad \lambda=\frac{4}{4+\kappa(x^2+y^2)}.
\end{equation}
Then, $\rkt$ is locally isometric to $\ekt$. The vector fields
$$
E_1=\frac{1}{\lambda}\partial_x-\tau y\xi,\quad E_2=\frac{1}{\lambda}\partial_y+\tau x\xi,\quad E_3=\partial_z=\xi,
$$
are a global orthonormal frame of $\rkt$. For our purpose, it is better to introduce polar coordinates $x=r\cos\theta,\ y=r\sin\theta$, $r>0$. The metric \eqref{eqmetricaEkt} is expressed as
$$
\langle,\rangle=\lambda^2(dr^2+r^2d\theta^2)+\left(dz-\lambda r^2\tau d\theta\right)^2,\qquad \lambda=\frac{4}{4+\kappa r^2}.
$$
Note that $\partial_r$ is horizontal, whereas $\langle\partial_\theta,\xi\rangle=-\lambda r^2\tau$. A positively oriented orthonormal frame is
\begin{equation}\label{eqpolarframe}
e_r=\frac{1}{\lambda}\partial_r,\qquad e_\theta=\frac{1}{r\lambda}\partial_\theta+\tau r\xi,\qquad \xi=\partial_z.
\end{equation}
In the same polar coordinates, the metric on the base $\mk$ is
$$
g_\kappa=\lambda^2(dr^2+r^2d\theta^2).
$$
As a matter of fact, $e_\theta$ is just the normalization of the horizontal lift of $\partial_\theta$.

Let $\Gamma$ be a circle of rotation about a fiber of $\pi_\kappa$. By homogeneity we can assume that the rotation axis is the vertical geodesic passing through the origin of $\rkt$. In this model, the rotations about this geodesic are just Euclidean rotations and thus up to a vertical translation, every non-trivial orbit in these coordinates is a round circle
$$
\Gamma_R=\{(R\cos\theta,R\sin\theta,0):0\leq\theta<2\pi\},
$$
contained in the section $\{z=0\}$. Hereinafter, $R>0$ will be fixed and thus we write $X(\pd)=\Gamma_R$ in the finite-radius case. If $\kappa<0$ we additionally impose $R<2/\sqrt{-\kappa}$. We emphasize that in the case $\kappa>0$, even if the boundary of $X$ is $\Gamma_R$, the immersion $X(D)$ may intersect the antipodal fiber omitted by the model and hence $X$ can \emph{escape} the coordinate chart $\rkt$. In $\s^2(\kappa)\times\r$, the antipodal fiber is also pointwise fixed by the rotations; in a Berger sphere, the antipodal fiber is itself a circle of rotation. We denote this last orbit by $\Gamma_\infty$ and treat it separately in Section~\ref{sec23}.

From now on, let $X:D\to\ekt$ be as in Theorem \ref{t1} and assume that $X$ is smooth up to the boundary. For the moment, assume that $X(\pd)=\Gamma_R$, with $R<\infty$. Our objective is to define a suitable orthonormal frame along $\Gamma_R$. Set 
$$
\lambda_R=\lambda(R),\qquad W(r)=\sqrt{1+\tau^2r^2},\qquad W=\sqrt{1+\tau^2R^2}.
$$
An arc-length parametrization for $\Gamma_R$ is
\begin{equation}\label{eqgamma}
\gamma(\ell)=R\left(\cos\frac{\ell}{R\lambda_RW},\sin\frac{\ell}{R\lambda_RW},0\right),\qquad \ell\in[0,L],\quad L=2\pi R\lambda_RW.
\end{equation}
We follow the notation in \cite[Section 3]{bue}. Recall that the tangent plane of the section $\{z=0\}$ is spanned by the vectors $e_r$ and $\gamma'$. Along $\Gamma_R$, its unit tangent $\gamma'=\frac{1}{R\lambda_RW}\partial_\theta$ and the upwards unit normal $\eta$ to $\{z=0\}$ are expressed in terms of the frame \eqref{eqpolarframe} as
\begin{equation}\label{eqeta}
\gamma'=\frac{e_\theta-\tau R\xi}{W},\qquad\eta=\frac{\tau R e_\theta+\xi}{W}.
\end{equation}
Moreover, the expression for $\eta$ is valid for any parallel by just varying $R$ and thus $\eta$ is the upwards unit normal to the section $\{z=0\}$. At $r=0$ we extend $\eta$ by $\xi$.

Whenever there is no confusion and in order to save notation, we commonly identify tangent vectors to $D$ with their images by $dX$. Let $\t$ be the unit tangent along $\pd$ such that $dX(\t)=\gamma'$. We choose $N$ so that $H\geq0$ and let $J$ denote $\pi/2$ rotation at the tangent plane given by $JY=N\times Y$. Since the frame $\{e_r,\gamma',\eta\}$ along $\Gamma_R$ is positively oriented, there exist smooth functions $a,b$ on $\pd$ such that the unit normal $N$ of $X$ along $\Gamma_R$ satisfies
\begin{equation}\label{eqNab}
N=ae_r+b\eta,\qquad a^2+b^2=1,\qquad \n=J\t=a\eta-b e_r.
\end{equation}
The exterior unit conormal $\mu$ along $\Gamma_R$ satisfies $\mu=\epsilon\n$ with $\epsilon\in\{1,-1\}$. We can choose a fixed $\epsilon$ since $\pd$ is connected. 

Just a word of caution regarding the orientation. The choice of $\t$ has been made according to the parametrization of $\Gamma_R$, where an orientation has been induced, but we do not know the orientation that $\t$ induces on $\pd$. If $\t_+$ is the unit tangent on $\pd$ that induces the positive orientation, then $\t$ and $\t_+$ are related by $\t_+=J\mu=-\epsilon\t$.

\subsection{Daniel's correspondence.}\label{sec22}

We recall some of the compatibility equations. The notation follows \cite{dan,dhm} and we work for a general surface $M$. Let $X:M\to\ekt$ be an isometric immersion of constant mean curvature $H$. Let $N$ be the unit normal, $\nu=\langle N,\xi\rangle$ the angle function and $T$ the tangent vector field on $M$ given by the relation
$$
\xi=dX(T)+\nu N.
$$
Of course, $|T|^2+\nu^2=1$. Let $g,S$ denote the induced metric and shape operator, respectively. The quadruple $(g,S,T,\nu)$ is called the \emph{fundamental data} of the immersion. Whenever there is no confusion and in order to save notation, we identify tangent vectors to $M$ with their images by $dX$. A useful equation derived in \cite[Proposition 3.3]{dan} is
$$
\nabla_YT=\nu(SY-\tau JY).
$$
Since $J$ is parallel, taking traces in an orthonormal basis of principal directions we obtain
\begin{equation}\label{eqdivTJT}
\div T=2H\nu,\qquad \div JT=2\tau\nu.
\end{equation}
A fundamental fact discovered by Daniel is the possibility of defining another isometric immersion of the same abstract surface $M$ into another $\ekt$ space, but whose fundamental data are related to those of $X$. We precise it next. Assume that $M$ is simply connected and let $\bk,\bt,\bh\in\r$ such that
\begin{equation}\label{eqrelacionDaniel}
\kappa-4\tau^2=\bk-4\bt^2,\qquad H^2+\tau^2=\bar{H}^2+\bt^2.
\end{equation}
The second condition implies the existence of an angle $\vartheta$ fulfilling the relation $\bt+i\bar{H}=e^{i\vartheta}(\tau+iH)$, or equivalently
\begin{equation}\label{eqrelaciontauHDaniel}
\bt=\tau\cos\vartheta-H\sin\vartheta,\qquad \bar{H}=\tau\sin\vartheta+H\cos\vartheta.
\end{equation}
If we define
$$
\bar{g}=g,\quad \bar{S}=e^{\vartheta J}(S-HId)+\bh Id,\quad\bar{T}=e^{\vartheta J}T,\quad \bar{\nu}=\nu,
$$
where $e^{\vartheta J}=\cos\vartheta Id+\sin\vartheta J$, then there exists an isometric immersion $\bx:M\to\e(\bk,\bt)$ having the quadruple $(g,\bar{S},\bar{T},\nu)$ as fundamental data; see \cite[Theorem~5.2]{dan}. The immersions $X,\bx$ are called \emph{sister immersions} and the angle $\vartheta$ is called the \emph{phase}.

% Space forms (outside the four-dimensional isometry group setting).
%Let us briefly discuss the case $\kappa=4\tau^2$. In this case, Gauss and Codazzi equations are readily fulfilled and thus Lawson's correspondence \cite{law} ensures the existence of an isometric immersion $\bx:M\to\e(\bk,\bt)$, where $\e(\bk,\bt)$ is also either $\r^3$ or $\s^3(\kappa)$, and Daniel's structure equations are also satisfied. The difference here is that we are prescribing a distinguished direction. In any case, Daniel's correspondence also generalizes Lawson's correspondence although just partially, as the former has only one degree of freedom (the phase) while the latter has two degrees of freedom; see \cite[Remark~3.1 in the arXiv version]{cms}. 

\subsection{Some particular cases.}\label{sec23}

Before proceeding further, we discuss some particular cases that can already be settled. First, assume that $H^2+\tau^2=0$. In such a case, we have a minimal immersion $X:D\to\mk\times\r$. It is known that the \emph{height function} $h=z\circ X$ satisfies $\nabla h=T$ and hence $\Delta h=\div T=0$ by \eqref{eqdivTJT}. Furthermore, $h=0$ on $\pd$ and the maximum principle yields that $h=0$ and thus $X(D)$ agrees with a compact disk in $\{z=0\}$ bounded by $\Gamma_R$. Henceforth, we assume that $H^2+\tau^2>0$.

Another case of interest occurs when $X(\pd)$ is a Hopf fiber $\Gamma_\infty$. In such a case, $\gamma'=\pm\xi$, hence $T=\pm\t$, $\nu=0$ and $\langle\mu,\xi\rangle=0$, hence the orthonormal frame \eqref{eqpolarframe} is not defined along $\Gamma_\infty$. Nevertheless, this case is also easily treated. First, assume that $H=0$. Since $\Gamma_\infty$ is a fiber and the unit conormal $\mu$ is orthogonal to it, we can apply a $\pi$-rotation about $\Gamma_\infty$ and smoothly glue $X(D)$ to its rotation to generate an immersed minimal sphere; see e.g. \cite[Section~2.2]{mato} for this type of constructions. By the Abresch-Rosenberg classification \cite{abro2}, the resulting immersion is congruent to the canonical minimal sphere. Thus $X(D)$ is one of its two hemispheres (see \cite[Section 3]{tormin} for the explicit model). If $H>0$, applying the divergence theorem to \eqref{eqdivTJT} yields
$$
2H\int_D\nu=\int_{\pd}\langle T,\mu\rangle=0,\qquad 2\tau\int_D\nu=\int_{\pd}\langle JT,\mu\rangle=\pm L,
$$
which is obviously a contradiction. In this case, we conclude the non-existence of an immersion $X$ of constant mean curvature $H>0$ and whose boundary is a Hopf fiber.

The final particular case occurs when $H=0$, $\tau>0$ and $X$ does not meet the omitted fiber of the coordinate model $\rkt$. Then, we can apply the maximum principle with minimal sections $\{z=c\}$ to conclude that $X(D)\subset\{z=0\}$, which is an open hemisphere of a minimal 2-sphere. However, if $X(D)$ meets such omitted fiber, the sweeping procedure does not even start. For instance, this occurs for the larger of the two spherical caps of $S_0$ delimited by the parallel $\Gamma_R$. We will overcome this difficulty in our general argument.

\subsection{The vertical flux.}\label{sec24}

Let $\Omega$ be the disk bounded by $\Gamma_R$ in the section $\{z=0\}$ and define $\Omega^*=\pi_\kappa(\Omega)$. Since $\pi_\kappa$ is the projection onto the first two coordinates and the radial curves are geodesics, $\Omega^*$ is a geodesic disk of coordinate radius $R$ in $\mk$. Denoting by $A(\Omega^*)$ the area of $\Omega^*$ computed in $\mk$, we have
$$
A(\Omega^*)=2\pi\int_0^Rr\lambda(r)^2=\pi R^2\lambda_R.
$$
When $\tau=0$, the restriction of $\pi_\kappa$ to the horizontal section is an isometry and in particular $A(\Omega^*)=A(\Omega)$. The following result relates $A(\Omega^*)$ to the geometry of the boundary of the immersion. For clarity reasons, we set
$$
I=-\epsilon\int_D\nu.
$$

\begin{lem}\label{lemflux}
With the above notation,
\begin{equation}\label{eqtnT}
\int_{\pd}\langle\t,T\rangle=-2\tau I,\quad \int_{\pd}\langle\n,T\rangle=-2H I.
\end{equation}
Moreover, $I=A(\Omega^*)$ unless the ambient is $\s^2(\kappa)\times\r$, in which case $I=A(\Omega^*)-4\pi m/\kappa$, for some $m\in\mathbb{Z}$. In particular,
\begin{equation}\label{eqinta}
\frac{1}{L}\int_{\pd}a\,d\l=-\frac{2HW}{L}I=-HR\frac{I}{A(\Omega^*)}.
\end{equation}
\end{lem}

\begin{proof}
The identities \eqref{eqtnT} follow from \eqref{eqdivTJT} and the divergence theorem, since $\mu=\epsilon\n=\epsilon J\t$. Now, we relate $I$ with $A(\Omega^*)$ and for that matter we distinguish between the values of $\tau$ and $\kappa$. First, if $\tau\neq0$ then $\langle\t,T\rangle=\langle\gamma',\xi\rangle=-\frac{\tau R}{W}$, and consequently
$$
-2\tau I=-\frac{\tau RL}{W}.
$$
Using $L=2\pi R\lambda_R W$ from \eqref{eqgamma} and $A(\Omega^*)=\pi R^2\lambda_R$, we conclude that $I=A(\Omega^*)$.

If $\tau=0$ and $\kappa\leq0$ we follow the same strategy as in \cite[Lemma 3.1]{bue}. The key here is that $\tau=0$ implies that $\pi_\kappa$ restricts to an isometry on the horizontal slice and hence $A(\Omega)=A(\Omega^*)$. We consider the 2-cycle $K=\epsilon X(D)+\Omega$ and orient $\Omega$ by $\xi$ and $X(D)$ by $\epsilon N$ so the orientations at the boundary cancel. Since the ambient has vanishing second homology group, $K$ is the boundary of a 3-chain and the divergence theorem to $\xi$ yields
$$
\epsilon\int_D\nu+A(\Omega)=0,
$$
or equivalently $I=A(\Omega)$. We conclude since $A(\Omega)=A(\Omega^*)$.

It remains to consider the ambient space $\s^2(\kappa)\times\r$. This time $K$ is not necessarily the boundary of a 3-chain, as $X(D)$ may wrap around the base a finite signed number of times. Let us discuss this situation. We have $H_2(\s^2(\kappa)\times\r)=\mathbb{Z}$ and its generator is any horizontal slice oriented by $\xi$. Thus, there exists $m\in\mathbb{Z}$ such that
$$
\epsilon X(D)+\Omega-m(\s^2(\kappa)\times\{0\})
$$
is the boundary of a 3-chain. The same divergence theorem argument yields
$$
I=A(\Omega^*)-\frac{4\pi}{\kappa}m.
$$
For the last equation, we have $\langle\n,T\rangle=a/W$ and $2WA(\Omega^*)=RL$, hence the second flux identity allows us to conclude.
\end{proof}

\section{The contact angle along the boundary}\label{seccap}

In this section, we prove that $X$ meets the section $\{z=0\}$ at constant angle along $\Gamma_R$. This will be done by studying the boundary of a suitable sister immersion and use the flux identities obtained in the previous section. 

Throughout this section, we assume $4H^2+\kappa>0$. The case $4H^2+\kappa\leq0$ will be treated independently in Section \ref{sec42}.

\subsection{The sister immersion.}\label{sec31}

Our purpose is to choose an adequate sister immersion and relate the geometry of its boundary with some boundary quantities of the original immersion. We have two specific requirements for the sister immersion: it has to take values in a Berger sphere, and the phase $\vartheta$ must be chosen so that $\sin\vartheta\neq0$. The justification of both requirements will be done in due course. For the construction of the sister immersion, we assume that $X(\pd)=\Gamma_R$ and that $H^2+\tau^2>0$. 

Suppose first that $H>0$. Since $4H^2+\kappa>0$, we can take $\bh=0$ and hence
$$
\bk=4H^2+\kappa>0,\qquad \bt^2=H^2+\tau^2>0,\qquad e^{i\vartheta}=\frac{\tau-iH}{\sqrt{H^2+\tau^2}}.
$$ 
Consequently, $X$ has a minimal sister immersion in the Berger sphere $\e(4H^2+\kappa,\sqrt{H^2+\tau^2})$.

If $H=0$ then both $\kappa,\tau>0$. The previous choice would give us $\sin\vartheta=0$ and this is not our intention. Nevertheless, take $\vartheta>0$ sufficiently small so that
$$
\bt=\tau\cos\vartheta>0,\qquad \bh=\tau\sin\vartheta,\qquad \bk=\kappa-4\tau^2\sin^2\vartheta>0.
$$
This time the sister immersion is no longer minimal but this fact will play no role in the sequel. 

Let $\bx:D\to\e(\bk,\bt)$ be the sister immersion and let $\bar{\gamma}$ be an arc-length parametrization of $\bx(\pd)$ so that $d\bx(\t)=\bg'$. Because the correspondence preserves the metric, $\gamma$ and $\bar{\gamma}$ have the same length $L$. Next, we relate the vertical component $f=\langle\bg',\bar{\xi}\rangle$ to the fundamental data of the original immersion. Recall that $\bar{T}=\cos\vartheta T+\sin\vartheta JT$. Since $\bar{\xi}=d\bx(\bar{T})+\nu\bar{N}$ and $\n=J\t$ one has
$$
f=\cos\vartheta\langle\t,T\rangle-\sin\vartheta\langle\n,T\rangle.
$$
We express $f$ in a more suitable way. Recall that $\langle\t,T\rangle=-\tau R/W$ and $\langle\n,T\rangle=a/W$, hence
\begin{equation}\label{eqf}
f=-\frac{\tau R\cos\vartheta+a\sin\vartheta}{W}.
\end{equation}
Here we justify the choice of the phase: since $\sin\vartheta\neq0$, $f$ is constant if and only if $a$ is constant and so it is $b$ in \eqref{eqNab}, hence $N$ makes a constant angle along $\Gamma_R$. Integrating \eqref{eqf} and by Lemma \ref{lemflux} and \eqref{eqrelaciontauHDaniel}, we get
\begin{equation}\label{eqintf}
\begin{aligned}
\int_0^Lf&=\cos\vartheta\int_0^L\langle\t,T\rangle-\sin\vartheta\int_0^L\langle\n,T\rangle\\
&=-2(\tau\cos\vartheta-H\sin\vartheta)I=-2\bt I.
\end{aligned}
\end{equation}

%
% Just for the record, when $H>0$ and the sister immersion is minimal, the choice of the phase yields
%$$
%\cos\vartheta=\frac{\tau}{\bt}\qquad \sin\vartheta=-\frac{H}{\bt},\qquad f=\frac{Ha-\tau^2R}{\bt W}.
%$$

\subsection{The sister boundary lemma.}\label{sec32}

The proof of the following lemma is inspired by the change of frame introduced by Espinar in the proof of \cite[Lemma~3.1]{esp}. In our setting, we move each point of the curve along its Hopf fiber by a suitable angle depending on the vertical component of its velocity. We use the model of the Berger sphere $\sb$ described in \cite[Section~3.1]{mato}. Consider the unit round sphere
$$
\s^3=\{(v,w)\in\mathbb{C}^2\colon|v|^2+|w|^2=1\},
$$
endowed with the restriction of the usual flat metric $\langle,\rangle_0$ on $\mathbb{C}^2$. Given the vector field $\hat{\xi}=(iv,iw)$, we regard $\sb$ as $\s^3$ endowed with the metric
$$
\langle X,Y\rangle=\frac{4}{\kappa}\left(\langle X,Y\rangle_0+\left(\frac{4\tau^2}{\kappa}-1\right)\langle X,\hat{\xi}\rangle_0\langle Y,\hat{\xi}\rangle_0\right).
$$
In this model, the Riemannian submersion $\pi_\kappa$ is the Hopf fibration
$$
\Pi:\sb\to\s^2(\kappa),\qquad \Pi(v,w)=\frac{2}{\sqrt{\kappa}}\left(v\bar{w},\frac{1}{2}(|v|^2-|w|^2)\right),
$$
whose vertical distribution is spanned by $\hat{\xi}$; consequently, $\xi=\frac{\kappa}{4\tau}\hat{\xi}$ is the unit Killing vector field of the submersion. 

\begin{lem}\label{lemaBerger}
Let $\gamma:[0,L]\to\sb$ be an arc-length parametrized closed curve and $f=\langle\gamma',\xi\rangle$. Then, for every odd integer $d$,
\begin{equation}\label{eqlemaBerger}
4\pi^2\leq\kappa L(\pi_\kappa(\gamma))^2+\left(2\pi d+\frac{\kappa}{2\tau}\int_0^L f\,d\ell\right)^2.
\end{equation}
In particular,
\begin{equation}\label{eqcorBerger}
4\pi^2\leq \kappa\left(L^2-L\int_0^Lf^2\right)+\left(2\pi d+\frac{\kappa}{2\tau}\int_0^Lf\right)^2.
\end{equation}
\end{lem}

\begin{proof}
First, assume that $\pi_\kappa(\gamma)$ is constant, hence $\gamma$ lies in a fiber of the Hopf fibration and therefore $f=\pm1$. Since $\gamma'=f\xi=f\frac{\kappa}{4\tau}i\gamma$, we can explicitly integrate $\gamma$ as
$$
\gamma(\ell)=e^{f\frac{\kappa}{4\tau}i\ell}\gamma(0).
$$
Because $\gamma$ is closed and $\gamma(L)=\gamma(0)$ we have 
$$
f\frac{\kappa}{4\tau}L=2\pi m,\qquad m\in\mathbb{Z},
$$
where, $|m|$ is the number of times that $\gamma$ wraps around the fiber. In this case, the right-hand side of \eqref{eqlemaBerger} is
$$
\left(2\pi d+\frac{\kappa}{2\tau}fL\right)^2=4\pi^2(d+2m)^2.
$$
Since $d$ is odd, $(d+2m)^2\geq1$ and the inequality holds trivially.

We now assume that $\pi_\kappa(\gamma)$ is non-constant and thus the length of its projection is non-trivial. Let $\gamma'^h=\gamma'-f\xi$ denote the horizontal component of $\gamma'$. Since the submersion $\pi_\kappa$ preserves the length of horizontal vectors and $|\gamma'^h|=\sqrt{1-f^2}$, we have
$$
L(\pi_\kappa(\gamma))=\int_0^L\sqrt{1-f^2}.
$$
By decomposing into real and imaginary parts,
$$
|\gamma'^h|_0^2=\frac{\kappa}{4}(1-f^2),\qquad \langle\gamma',i\gamma\rangle_0=\frac{\kappa}{4\tau}f.
$$
Let $\phi:[0,L]\to\r$ be the function defined by
$$
\phi'=c\sqrt{1-f^2}-\frac{\kappa}{4\tau}f,\quad \phi(0)=0,\qquad c=\frac{\pi d+\frac{\kappa}{4\tau}\int_0^Lf}{\int_0^L\sqrt{1-f^2}}.
$$
Then, $\phi(L)=\pi d$. With this function, set $\beta=e^{i\phi}\gamma$. Since $\gamma$ is closed and $d$ is odd, $\beta(0)=-\beta(L)$. Moreover,
$$
\beta'=e^{i\phi}(i\phi'\gamma+\gamma')=e^{i\phi}(c\sqrt{1-f^2}i\gamma+\gamma'^h).
$$
Both terms are orthogonal for the round metric of $\s^3$ and thus
$$
|\beta'|_0^2=\left(\frac{\kappa}{4}+c^2\right)(1-f^2).
$$
Finally, bearing in mind that $\beta$ joins two antipodal points we conclude
$$
\pi\leq L_0(\beta)=\sqrt{\frac{\kappa}{4}+c^2}\int_0^L\sqrt{1-f^2}.
$$
Squaring and substituting the value of $c$ yields \eqref{eqlemaBerger}.

To obtain \eqref{eqcorBerger}, we apply the Cauchy-Schwarz inequality.
$$
L(\pi_\kappa(\gamma))^2=\left(\int_0^L\sqrt{1-f^2}\right)^2\leq L\int_0^L(1-f^2)=L^2-L\int_0^Lf^2.
$$
Substituting again in \eqref{eqlemaBerger} we conclude with \eqref{eqcorBerger}.
\end{proof}

The estimate \eqref{eqlemaBerger} can also be deduced from the formula for the Carnot--Carath\'eodory distance between two points on the same Hopf fiber of the unit sphere, see \cite[Theorem 4]{cmv}. 

We are in position to prove the main result of this section.

\begin{teo}\label{t2}
Let $X$ be as in the statement of Theorem \ref{t1} and suppose that $X(\pd)=\Gamma_R$. Then, the functions $a,b$ in \eqref{eqNab} are constant. After a suitable choice of the center of $\Gamma_R$ in $\s^2(\kappa)\times\r$, the unit normal $N$ along $\Gamma_R$ is
\begin{equation}\label{eqNGammaR}
N_{|_{\pd}}=-HR\,e_r\pm\sqrt{1-H^2R^2}\,\eta.
\end{equation}
\end{teo}

\begin{proof}
Recall that the case $H=\tau=0$ was already discussed in Section~\ref{sec23}.

Let $\bx$ and $\bg$ be the sister immersion and the parametrization of the sister boundary, respectively, as defined in Section \ref{sec31}. We apply Lemma \ref{lemaBerger} and prove that $f=\langle\bg',\bar{\xi}\rangle$ is constant. By applying \eqref{eqcorBerger} and substituting Eq. \eqref{eqintf} we obtain
\begin{equation}\label{eqestimate}
4\pi^2\leq\bk\left(L^2-L\int_0^Lf^2\right)+(2\pi d-\bk I)^2.
\end{equation}

First, assume that the ambient space is different from $\s^2(\kappa)\times\r$. Then, Lemma \ref{lemflux} ensures that $I=A(\Omega^*)$. Taking $d=1$ in \eqref{eqestimate} and after some manipulations we get
$$
L\int_0^Lf^2\leq L^2-4\pi A(\Omega^*)+\bk A(\Omega^*)^2.
$$
Now, by the expressions of $L$ and $A(\Omega^*)$ and since $L(\partial\Omega^*)=2\pi R\lambda(R)$, we have $L^2-L(\partial\Omega^*)^2=4\tau^2A(\Omega^*)^2$. Since $\Omega^*$ is a geodesic disk, equality holds in the isoperimetric inequality on $\mk$, hence $L(\partial\Omega^*)^2=4\pi A(\Omega^*)-\kappa A(\Omega^*)^2$. Adding both equations we obtain
\begin{equation}\label{eqrelacionLA}
L^2=4\pi A(\Omega^*)+(4\tau^2-\kappa)A(\Omega^*)^2.
\end{equation}
By Eqns. \eqref{eqrelacionDaniel} and \eqref{eqrelacionLA}, we apply Cauchy-Schwarz and conclude
$$
L\int_0^Lf^2\leq 4\bt^2A(\Omega^*)^2=\left(\int_0^L f\right)^2\leq L\int_0^Lf^2.
$$
Thus, all inequalities are equalities and in particular $f$ is constant.

Now, suppose that the space is $\s^2(\kappa)\times\r$. In this case, $I=A(\Omega^*)-4\pi m/\kappa$ for some $m\in\mathbb{Z}$. We take $d=1-2m$ in \eqref{eqestimate} and in particular
$$
I-\frac{2\pi d}{\kappa}=A(\Omega^*)-\frac{2\pi}{\kappa}.
$$
This time, \eqref{eqrelacionLA} for $\tau=0$ gives
\begin{align*}
L^2+\kappa I^2-4\pi d I&=L^2+\kappa\left(I-\frac{2\pi d}{\kappa}\right)^2-\frac{4\pi^2 d^2}{\kappa}\\
&=4\pi A(\Omega^*)-\kappa A(\Omega^*)^2+\kappa\left(A(\Omega^*)-\frac{2\pi}{\kappa}\right)^2-\frac{4\pi^2d^2}{\kappa}\\
&=\frac{4\pi^2}{\kappa}(1-d^2).
\end{align*}
On the other hand, expanding the square in \eqref{eqestimate} we get
$$
L\int_0^Lf^2\leq L^2+\bk I^2-4\pi d I+\frac{4\pi^2}{\bk}(d^2-1).
$$
Since $\bk-4\bt^2=\kappa$ and by \eqref{eqintf} we finally conclude
\begin{align*}
0&\leq L\int_0^Lf^2-\left(\int_0^Lf\right)^2\\
&\leq L^2+\kappa I^2-4\pi dI+\frac{4\pi^2}{\bk}(d^2-1)\\
&=4\pi^2(d^2-1)\left(\frac{1}{4H^2+\kappa}-\frac{1}{\kappa}\right)\leq0.
\end{align*}
Again, $f$ is constant and furthermore $d^2=1$ which yields $m=0$ or $m=1$. If $m=0$ we already have $I=A(\Omega^*)$, whereas if $m=1$ then
$$
I=-\left(\frac{4\pi}{\kappa}-A(\Omega^*)\right).
$$
The quantity in the parenthesis is just the area of the complementary disk of $\Omega^*$ in $\s^2(\kappa)$. Taking the antipodal point as center of $\Gamma_R$ and after the correspondent changes of signs we would have $I=A(\Omega^*)$ as desired. 

In any case, since $f$ is constant and $\sin\vartheta\neq0$, \eqref{eqf} yields that $a$ is constant. By \eqref{eqinta}, $a=-HR$ and in particular, $HR\leq1$. By connectedness of $\pd$ and \eqref{eqNab}, $b$ is also constant and $b=\pm\sqrt{1-H^2R^2}$ with fixed sign, which yields \eqref{eqNGammaR}.
\end{proof}

\section{Proof of Theorem \ref{t1}}\label{sec4}

In this final section we prove Theorem \ref{t1}. We already know that $X$ intersects $\{z=0\}$ at constant angle along $\Gamma_R$ and explicitly determined $N_{|_{\Gamma_R}}$. We will conclude by proving the existence of a parallel of the canonical sphere $S_H$ that agrees with $\Gamma_R$ and along which $N_H=N$. Gluing $X(D)$ with a suitable spherical cap of $S_H$ determined by $\Gamma_R$ will prove the result.

\subsection{The case $4H^2+\kappa>0$.}\label{sec41}

Let $\Psi:\s^2\to\ekt$ denote the immersion of the sphere $S_H$ of constant mean curvature $H$. We take advantage of the rotational symmetry of $S_H$ and describe its profile and its unit normal with respect to radial quantities. We follow the notation of Section~\ref{sec21}. For general formulas for rotational surfaces in these coordinates, see \cite[Section~2.3]{gami}. 

First, assume that $H>0$. The remaining case $H=0,\ \tau>0$ will be treated in Remark \ref{remark}. Consider a portion of $S_H$ given by a radial graph with profile $(r,0,z(r))$. We write its unit normal as
\begin{equation}\label{eqNH}
N_H=a(r)e_r+b(r)\eta(r),\qquad \eta(r)=\frac{\tau r e_\theta+\xi}{W(r)}.
\end{equation}
An easy computation using the orthonormal frame \eqref{eqpolarframe} yields
$$
N_H=\epsilon\frac{-z'e_r+\lambda\tau re_\theta+\lambda\xi}{\sqrt{z'^2+\lambda^2(1+\tau^2r^2)}},
$$
where $\epsilon$ is the sign of $\langle N_H,\xi\rangle$. Let us write $N_H=(N^r,N^\theta,N^\xi)$ with respect to the coordinate frame $\{\partial_r,\partial_\theta,\xi\}$. If we extend $N_H$ to $\ekt$ by making it constant along the fibers and still name it $N_H$, and denote by $\bar{\div}$ to the ambient divergence, one has
$$
2H=-\bar{\div} N_H=-\frac{1}{r\lambda^2}\frac{d}{dr}(r\lambda a(r)).
$$
Integrating from $0$ to $r$ yields 
\begin{equation}\label{eqabzprima}
a(r)=-Hr,\qquad b(r)=\epsilon\sqrt{1-H^2r^2},\qquad z'=\epsilon\frac{Hr\lambda\sqrt{1+\tau^2r^2}}{\sqrt{1-H^2r^2}}.
\end{equation}
In particular, the equator of $S_H$ is attained at $r_{eq}=1/H$. Since we deduced that $HR\leq1$ at the end of the proof of Theorem \ref{t2}, then $R\leq 1/H=r_{eq}$ and thus the coordinate radius of $\Gamma_R$ is at most the coordinate radius of the equator of $S_H$. We distinguish cases:
\begin{enumerate}
\item If $R<1/H$ then there are two parallels of $S_H$ with coordinate radius $R$, each one lying at a hemisphere of $S_H$ and satisfying $b(R)=\pm\sqrt{1-H^2R^2}$; we choose the parallel for which $b(R)=b$.
\item If $R=1/H$ then $\Gamma_R$ is itself the equator of $S_H$, where necessarily $b(R)=b=0$.
\end{enumerate}
In both cases and after a vertical translation, we can place $\Gamma_R$ as a parallel of $S_H$ where $N_H$ and $N$ agree.

Let $S_H^1,S_H^2$ denote the spherical caps of $S_H$ delimited by $\Gamma_R$ and let $\mu_1=-\mu_2$ denote their corresponding exterior unit conormals. If $\Gamma\subset\s^2$ is the chosen parallel such that $\Psi(\Gamma)=\Gamma_R$, denote by $C_1,C_2$ the spherical caps of $\s^2$ with common boundary $\Gamma$ and such that $\Psi(C_k)=S_H^k$, $k=1,2$. Since $N=N_H$ along $\Gamma_R$, their tangent planes agree and thus either $\mu_1$ or $\mu_2$ agrees with $\mu$, say $\mu_1$ for definiteness. Then, take the cap $S_H^2$, glue it with $X(D)$ along $\Gamma_R$ and denote the resulting surface by $S$. On the parameter domains we define
$$
F(p)=\left\lbrace
\begin{array}{lll}
X(p)&\mathrm{if}&p\in D,\\
\Psi(p)&\mathrm{if}&p\in C_2.
\end{array}
\right.
$$
Thus, $F$ is an immersion of a topological sphere to $\ekt$ of constant mean curvature $H$. The unit normals agree and the exterior conormals are opposite along $\Gamma_R$, so is $C^1$. In graphical coordinates the two pieces satisfy the same constant mean curvature equation and hence $F$ is real analytic.

By the Abresch-Rosenberg uniqueness theorem \cite{abro1,abro2}, $F$ is congruent to $\Psi$. Since $F$ agrees with $\Psi$ on $C_2$, analytic continuation and a covering argument applied to the Legendrian lifts show that $X$ parametrizes the complementary cap $S_H^1=\Psi(C_1)$ exactly once (cf.~\cite[Theorem 1.6 and Lemma 2.4]{gami} for the embedding of the Legendrian lift of $\Psi$).

\begin{remark}\label{remark}
If $H=0$ and $\tau>0$ then the equator of $S_0$ is the omitted Hopf fiber of the coordinate model $\rkt$. For $R<\infty$, Theorem \ref{t2} gives $N=\pm\eta$ along $\Gamma_R$. We orient $S_0$ so that $N_0=N$ along $\Gamma_R$; the fact that $H=0$ allows us to take either orientation on $S_0$. Since $\Gamma_R$ is a parallel of $S_0$, we can glue $X(D)$ and the spherical cap of $S_0$ bounded by $\Gamma_R$ whose exterior unit conormal is opposite to the one of $D$ and conclude as above.
\end{remark}

\subsection{The case $4H^2+\kappa\leq0$.}\label{sec42}

Assume that $4H^2+\kappa\leq0$, which implies $\kappa\leq0$ and that the coordinate model $\rkt$ is global. Let $E_H$ denote the unique, up to isometries, rotational surface in $\ekt$ of cmc $H$ and intersecting orthogonally the rotation axis. It is known that $E_H$ is an entire vertical graph over $\mk$, see \cite{nero,pen}, and up to a vertical translation $E_0$ is identified with the section $\{z=0\}$.

In \cite{nsst}, the authors proved that when $H\leq 1/2$, a compact immersed cmc surface in $\h^2\times\r$ bounded by a horizontal circle is a piece of $E_H$, settling the analog of the spherical cap problem in such a range. Note that no hypothesis on the topology of the surface is assumed. After a search in the literature, the author has not found an analog to this result for $\widetilde{\mathrm{SL}}_2(\r)$, the remaining $\ekt$ space that admits this non-trivial range of entire vertical graphs. For completeness, we prove it next.

\begin{proof}
Let $M$ be a compact surface as in the statement of Theorem \ref{t1}. As in Section \ref{sec21}, we can assume that $X(\partial M)=\Gamma_R$. If $H=0$, the maximum principle applied to the minimal sections $\{z=c\}$ yields that $X(M)\subset E_0$. Assume that $H>0$ and follow the notation of Section \ref{sec21}. Observe that the proof of Lemma \ref{lemflux} is independent of the topology of $M$. Since $\kappa<0$, by \eqref{eqinta} there exists $p\in\partial M$ such that $a(p)=-HR$ and hence $b(p)=\pm\sqrt{1-H^2R^2}$; for definiteness, say $b(p)=\sqrt{1-H^2R^2}$, which yields
$$
N(p)=-HR\,e_r+\sqrt{1-H^2R^2}\,\eta,
$$
and in particular $N(p)$ points upwards. Up to a vertical translation and a $\pi$-rotation about a horizontal geodesic through the origin, we can assume that $\Gamma_R$ is a parallel of $E_H$ whose global unit normal $N_H$ points upwards. Because for $\kappa\leq0$ the fibers of the submersion have infinite length and by compactness of $X(M)$, we can move $E_H$ by vertical translations with decreasing height until it is disjoint from $X(M)$. Then, we move back $E_H$ by vertical translations increasing its height until $X(M)$ and $E_H$ intersect for the first time at some $q$. We distinguish cases.
\begin{itemize}
\item If $q$ is interior to $X(M)$ and $N(q)=N_H(q)$, then we arrive to a contradiction by the maximum principle. If $N(q)=-N_H(q)$ then we reverse the orientation on $M$ so that the mean curvature of $X(M)$ at $q$ is $-H$, hence $X(M)$ lies locally above $E_H$ around $q$. This contradicts the mean curvature comparison principle. 
\item If $q$ is a boundary point of $X(M)$, then the whole boundary $\Gamma_R$ is a first set of intersection, hence we can take $q=p$. Since $N_H$ is given by \eqref{eqNH} for $\epsilon=1$ and $a(r)=-Hr$ by \eqref{eqabzprima}, it suffices to take the coordinate radius $r=R$ to conclude that $N(q)=N_H(q)$. We apply the maximum principle in its boundary version and conclude that $X$ parametrizes the compact
disk of $E_H$ bounded by $\Gamma_R$ and meeting the rotation axis orthogonally.
\end{itemize}
\end{proof}

\begin{remark}
Our argument recovers Espinar's solution to the spherical cap conjecture in $\mathbb R^3$ \cite{esp}. Indeed, assume that $\kappa=\tau=0$ and $H>0$. In this case, $W=\lambda_R=1$, $L=2\pi R$ and $I=\pi R^2$. Daniel's correspondence for $\kappa=\tau=0$ yields a minimal sister immersion in the round sphere of radius $1/H$, corresponding to the parameters $\bar\kappa=4H^2,\ \bar\tau=H,\ \vartheta=-\pi/2$. With the corresponding Hopf vector field, Eqns. \eqref{eqf} and \eqref{eqintf} become $f=a$ and $\int_0^L f=-HRL$. Observe that Lemma \ref{lemaBerger} also holds when $\bar\kappa=4\bar\tau^2$, since its proof applies without modifications to the round metric. Taking $d=1$ in \eqref{eqcorBerger}, we obtain
$$
\pi^2\leq H^2\left(L^2-L\int_0^L f^2\right)
+\left(\pi+H\int_0^L f\right)^2.
$$
Since $2\pi H\int_0^L f=-H^2L^2$, we conclude that
$$
L\int_0^L f^2\leq
\left(\int_0^L f\right)^2
\leq L\int_0^L f^2.
$$
Consequently, $f=a=-HR$ is constant and thus $X$ meets the plane containing $\Gamma_R$ at a constant angle. Arguing as in Section \eqref{sec41} and applying Hopf's uniqueness theorem, we conclude that $X$ parametrizes a spherical cap.
\end{remark}

\subsection*{Ethics declarations.}

The author declares no conflict of interest.

\subsection*{AI usage.}

The author used AI as a research assistant during the preparation of the manuscript. Specifically, the key estimate in Lemma \ref{lemaBerger} was suggested by the AI when the author explored this problem with the intuition that the Lawson correspondence established in \cite{esp} could be adapted to the Daniel correspondence along with the tools that he developed in his previous work \cite{bue}. It also simplified some of the mathematical arguments. The possible statements, simplifications and proofs suggested by the AI have been verified independently by the author, who takes full responsibility for the final content of the manuscript.

%%%%%%
\subsection*{Acknowledgment.}

Partially supported by the grant PID2025-167696NB-I00, funded by 

\noindent MICIU/AEI/10.13039/501100011033, Spain.

Universidad de Murcia. \emph{E-mail address:} jabueno@um.es

\end{document}